\documentclass[a4paper,12pt,reqno]{amsart}
\usepackage[a4paper,top=2cm,bottom=2cm,left=2.2cm,right=2.2cm]{geometry}

\usepackage{orcidlink}
\usepackage[cal=cm,scr=euler]{mathalfa}
\usepackage{microtype}
\usepackage{mlmodern}

\usepackage[utf8]{inputenc}
\usepackage[english]{babel}

\usepackage{amsmath,amssymb,amsfonts,amsthm}
\usepackage{graphicx,tikz}
\usetikzlibrary{arrows,matrix}
\usepackage[table]{xcolor}
\usepackage[centertableaux]{ytableau}
\usepackage{array}
\usepackage{booktabs}
\usepackage{tabularx}
\usepackage{hyperref}

\theoremstyle{plain}
\newtheorem{theorem}{Theorem}[section]

\newtheorem{lemma}[theorem]{Lemma}
\newtheorem{proposition}[theorem]{Proposition}
\newtheorem{conjecture}[theorem]{Conjecture}

\theoremstyle{definition}

\theoremstyle{remark}
\newtheorem{remark}[theorem]{Remark}

\numberwithin{equation}{section}

\title[ Higher 2-adic Congruences for the parity bias of missing Integers in Overpartitions]{Higher 2-adic Congruences for the parity bias of missing integers in overpartitions}

\author[B. K. Sarmah]{Bipul Kumar Sarmah\, \orcidlink{0000-0001-7192-8664}}
\address{Department of Mathematical Sciences, Tezpur University, Napaam, 784028, Assam, India}
\email{bipul@tezu.ernet.in}

\author[G. Kalita]{Gitartha Kalita\, \orcidlink{0009-0004-6073-9584}}
\address{Department of Mathematical Sciences, Tezpur University, Napaam, 784028, Assam, India}
\email{gitartha.kalita062000@gmail.com}


\begin{document}

\begin{abstract}
Bhoria, Eyyunni, and Santra recently studied partitions and overpartitions with a prescribed number of missing integers and investigated congruences for the difference between the numbers of objects having an even and an odd number of missing integers. In this paper, we investigate the arithmetic properties of the corresponding difference $\overline{\mathcal{M}}(n)$ for overpartitions modulo higher powers of $2$. We establish an explicit congruence modulo $16$ involving the divisor function and the number of representations of $n$ as a sum of two positive squares. As consequences, we obtain congruences for several arithmetic families of integers. We also give a combinatorial analysis of the contributions from partitions with prescribed numbers of distinct part sizes, using conjugation and its fixed points to explain the modulo $8$ congruence. Furthermore, we derive a generating function expansion modulo $32$, express its coefficients in terms of auxiliary counting functions, and establish a parity congruence for one of these functions.
\end{abstract}

\maketitle

\section{Introduction}
A partition of a non-negative integer $n$ is a sequence $\lambda=(\lambda_{1}^{a_1}, \lambda_{2}^{a_2}, \ldots, \lambda_{\ell}^{a_{\ell}})$ with \[\lambda_{1}\geq \lambda_{2} \geq \cdots \geq \lambda_{\ell} \geq 1 \quad \text{and}\quad \sum_{i=1}^{\ell}a_{i}\lambda_{i} = n,\] where $a_{i}$ is the multiplicity of the part $\lambda_{i}.$
For example, the three partitions of $3$ are
\[
  (3), \quad (2,1), \quad (1^{3}).
\]

Integer partitions and their associated statistics play a central role in combinatorics and analytic number theory. Among these statistics, the minimal excludant $(mex)$, defined as the smallest positive integer that does not occur as a part of a partition, has attracted considerable attention. In the partition setting the $mex$ first appeared, under the name ``least gap'', in the work of Grabner and Knopfmacher \cite{GrabnerKnopfmacher}; it was later studied from a combinatorial viewpoint by Andrews and Newman \cite{AndrewsNewman2019,AndrewsNewman2020}. These works have led to several generalizations and to connections between the mex and other classical partition statistics.

A related statistic, the number of missing integers of a partition, was recently studied by Bhoria, Eyyunni, and Santra \cite{BhoriaEyyunniSantra}. A positive integer is called a missing integer of a partition if it is strictly smaller than the largest part and does not occur as a part. For the partition $\lambda=(7,5,5,1,1,1)$ of $20$ the set of missing integers is $\{6,4,3,2\}$. Thus this statistic counts all gaps below the largest part, not only the smallest one. This statistic is closely related to both the minimal and the maximal excludant; see, e.g., \cite{BhoriaEyyunniSantra,Chern2021}. In particular, Bhoria, Eyyunni, and Santra derived generating functions for partitions with a prescribed number of missing integers and studied arithmetic properties of the resulting functions.

Throughout, we use the standard $q$-series notation \cite{Andrews1984} 
\begin{align*}
(a;q)_n =& \prod_{j=0}^{n-1}(1-aq^j),\\
(a;q)_\infty =& \prod_{j=0}^{\infty}(1-aq^j), \ \text{where} \ |q|<1\\
E_n =& (q^n;q^n)_{\infty}.
\end{align*}

The same statistic can be defined for overpartitions. Recall that an \emph{overpartition} of a non-negative integer $n$ is a partition of $n$ in which the first occurrence of each distinct part may be overlined. Overpartitions were introduced systematically by Corteel and Lovejoy \cite{CorteelLovejoy2004} and have since become an important object of study in partition identities, $q$-series, and congruences. For example, the eight overpartitions of $3$ are
\[(3),\quad (\overline{3}), \quad (2, 1), \quad (\overline{2}, 1), \quad (2, \overline{1}), \quad (\overline{2}, \overline{1}), \quad (1^{3}), \quad (\overline{1}, 1^{2}).\]
The generating function for the number $\overline{p}(n)$ of overpartitions of $n$ is

\[
\sum_{n\geq0}\overline{p}(n)q^n
=
\frac{(-q;q)_\infty}{(q;q)_\infty}.
\]

In \cite{BhoriaEyyunniSantra} they extended the notion of missing integers to overpartitions.

\begin{theorem}[\cite{BhoriaEyyunniSantra}] Let $\overline{M}(n,s)$ denote the number of overpartitions of $n$ with exactly $s$ missing integers. Then
\[
\sum_{n\geq0} \sum_{s\geq0} \overline{{M}}(n,s)w^s q^n = \frac{((w-2)q;q)_{\infty}}{(wq;q)_{\infty}}.
\]
\end{theorem}

 Substituting $w=-1$ yields the parity of the number of missing integers. More precisely, let $\overline{M}_e(n)$ and $\overline{M}_o(n)$ be the numbers of overpartitions of $n$ with an even and an odd number of missing integers, respectively, and put $\overline{\mathcal{M}}(n) =\overline{M}_e(n) - \overline{M}_o(n)$. Then

\begin{equation}
\sum_{n\geq0}
\overline{\mathcal{M}}(n)q^n=\sum_{n\geq0}
\bigl(\overline{M}_e(n)-\overline{M}_o(n)\bigr)q^n = \frac{(-3q;q)_{\infty}}{(-q;q)_{\infty}}.\label{eq:main.gf}
\end{equation}

This identity allows us to study the arithmetic of $\overline{\mathcal{M}}(n)$ by $ q$-series methods. The first congruence for $\overline{\mathcal{M}}(n)$ was proved in \cite{BhoriaEyyunniSantra}:

\begin{theorem}[\cite{BhoriaEyyunniSantra}] \label{thm:q2}
For $n \ge 0,$ we have
\[
\overline{\mathcal{M}}(n)\equiv
\begin{cases}
\begin{aligned}
1
\end{aligned}
\begin{aligned}
& \ \pmod{4}
\end{aligned}
& \text{if } n=0,\\[1ex]
\begin{aligned}
2
\end{aligned}
\begin{aligned}
& \ \pmod{4}
\end{aligned}
& \text{if } n\ \text{is a square },\\[1ex]
\begin{aligned}
0
\end{aligned}
\begin{aligned}
& \ \pmod{4}
\end{aligned}
& \text{if } n\ \text{is not a square}.\\[1ex]
\end{cases}
\]
\end{theorem}
The proof in \cite{BhoriaEyyunniSantra} reduces \eqref{eq:main.gf} modulo $4$ and applies Jacobi's triple product identity. The appearance of squares in Theorem \ref{thm:q2} is striking: modulo $4$, $\overline{\mathcal{M}}(n)$ is nonzero only when $n$ is a square. Very recently, Du and Singh \cite{DuSingh} investigated the parity bias of missing integers in partitions and overpartitions using analytic methods. In particular, they established eventual positivity results for a broader family of generating functions by employing the circle method. The present work addresses a complementary arithmetic question, namely, the behaviour of the coefficients of the overpartition parity bias generating function modulo higher powers of $2$.

Theorem \ref{thm:q2} raises the question whether finer arithmetic structure appears modulo higher powers of $2$. This question was also posed in \cite{BhoriaEyyunniSantra}. In the overpartition case, this question leads naturally to the study of the coefficients of  $\frac{(-3q;q)_\infty}{(-q;q)_\infty}$ modulo $2^{x}$ for $x \ge 2$. In addition to its generating function proof, the congruence modulo $4$ admits a direct combinatorial explanation, only overpartitions with one distinct part size contribute nontrivially. This reduction leads to a divisor-counting argument. We next investigate how this structural approach extends modulo $8$, where partitions with two distinct part sizes also contribute.

\section{Main Results}
We extend the study initiated in \cite{BhoriaEyyunniSantra} by establishing congruences modulo $8$ and $16$ and deriving a further generating function expansion modulo $32$. Our approach combines elementary manipulations of \eqref{eq:main.gf} with classical product and theta series identities. In particular, we show how Theorem \ref{thm:q2} refines modulo 8 and 16, and that $\overline{\mathcal{M}}(n)$ then depends on the number of divisors of $n$ and on ways of expressing $n$ as a sum of two squares. Guided by numerical data, we extend it to the moduli $8$ and $16$ in Theorems \ref{thm:q3}-\ref{thm:q6}. 

The results have both combinatorial and arithmetic aspects. The arithmetic results provide explicit congruences for $\overline{\mathcal{M}}(n)$ and for several arithmetic families. The combinatorial aspect is the most visible in modulo $8$. After reducing the signed contribution of each overpartition, the problem reduces to determining the parity of the number of partitions with two distinct part sizes. The conjugation pairs of these partitions, leaving only the self-conjugate ones to be counted. This approach provides a structural explanation for the modulo $8$ congruence in terms of partition shapes and divisor pairs.

\begin{theorem} \label{lem:q3}
    Let
    \[
    \overline{\mathcal{M}}(q) = \sum_{n \ge 0}\overline{\mathcal{M}}(n)q^n.
    \]
    Then
    \[
    \overline{\mathcal{M}}(q) \equiv \phi(-q) \ + 4 \sum_{k \ge 1}q^{k^2} \ \pmod{8},
    \]
    coefficientwise.
\end{theorem}

\begin{theorem}\label{thm:q3}
For every integer $n \ge 0,$
\[
\overline{\mathcal{M}}(n)\equiv
\begin{cases}
\begin{aligned}
1
\end{aligned}
\begin{aligned}
& \ \pmod8
\end{aligned}
& \text{if } n =0,\\[1ex]
\begin{aligned}
2
\end{aligned}
\begin{aligned}
& \ \pmod{8}
\end{aligned}
& \text{if } n\ \text{is a square and odd},\\[1ex]
\begin{aligned}
6
\end{aligned}
\begin{aligned}
& \ \pmod{8}
\end{aligned}
& \text{if } n\ \text{is a square and even},\\[1ex]
\begin{aligned}
0
\end{aligned}
\begin{aligned}
& \ \pmod{8}
\end{aligned}
& \text{if } n\ \text{is not a square}.\\[1ex]
\end{cases}
\]

\end{theorem}

\begin{theorem}\label{lem:q4}
Let $d(n)$ denotes the number of positive divisors of $n$ and 
\[
t(n)=\# \{ (i,j) \in \mathbb{Z}_{>0}^{2} : i^2 + j^2 = n \}.
\]
Then for every $n \ge 0$,
    \begin{align*}
    \sum_{n\ge 0}\overline{\mathcal{M}}(n)q^n    \equiv& 1+2\sum_{n\ge 1}(-1)^{n}q^{n^2} + 4\sum_{n \ge 1} d(n)q^{n}+ 8\sum_{n \ge 1 }t(n)q^{n} \pmod{16}.
    \end{align*}
\end{theorem}

\begin{theorem} \label{thm:q4}
    For all $n \ge 0,$ 
    \[
    \overline{\mathcal{M}}(4n+2)\equiv \ 0 \pmod{16}.
    \]
\end{theorem}

\begin{theorem} \label{thm:q5}
For $n \ge 0,$
\begin{equation*}
\overline{\mathcal{M}}(2^n) \equiv 
\begin{cases}
\begin{aligned}
& 2 \ \pmod{16}
\end{aligned}
& \text{if } n=0,\\[1ex]
\begin{aligned}
& 0 \ \pmod{16}
\end{aligned}
& \text{if } n\equiv 1 \pmod{4},\\[1ex]
\begin{aligned}
& 14 \ \pmod{16}
\end{aligned}
& \text{if } n\equiv 2 \pmod{4},\\[1ex]
\begin{aligned}
& 8 \ \pmod{16}
\end{aligned}
& \text{if } n\equiv 3 \pmod{4},\\[1ex]
\begin{aligned}
& 6 \ \pmod{16}
\end{aligned}
& \text{if } n\equiv 0 \pmod{4},\ n \ge 1. 
\end{cases}
\end{equation*}
Equivalently, for $n\ge 1$
\[
\overline{\mathcal{M}}(2^{n+4})\equiv\overline{\mathcal{M}}(2^n)\pmod{16}.
\]    
\end{theorem}

\begin{theorem} \label{thm:q6}
Let $p \ge 3$ be a prime. For every $n \ge 0,$
\begin{equation*}
\overline{\mathcal{M}}(p^n) \equiv 
\begin{cases}
\begin{aligned}
& 2 \ \pmod{16}
\end{aligned}
& \text{if } n\equiv 0 \pmod{4},\\[1ex]
\begin{aligned}
& 8 \ \pmod{16}
\end{aligned}
& \text{if } n\equiv 1 \pmod{4},\\[1ex]
\begin{aligned}
& 10 \ \pmod{16}
\end{aligned}
& \text{if } n\equiv 2 \pmod{4},\\[1ex]
\begin{aligned}
& 0 \ \pmod{16}
\end{aligned}
& \text{if } n\equiv 3 \pmod{4}. \nonumber
\end{cases}
\end{equation*}
Equivalently,
\[
\overline{\mathcal{M}}(p^{n+4})\equiv\overline{\mathcal{M}}(p^n)\pmod{16}.
\]  
\end{theorem}

We recall Jacobi's triple product identity \cite{Andrews1984},
\begin{align*}
    \sum_{n=-\infty}^{\infty} z^n q^{n^2} = (-q/z; q^2)_\infty (-zq; q^2)_\infty (q^2; q^2)_\infty.
\end{align*}
By setting $z = -1$ and writing
\begin{align*}
    \phi(q) =& \sum_{n \in \mathbb{Z}}q^{n^2},  \\
\end{align*}
we obtain,
\begin{align}
    \sum_{n\ge 0}J(n)q^n = \ \phi(-q) = \  1 + 2 \sum_{n \ge 1} (-1)^n q^{n^2} =\ \frac{E_1^2}{E_2}. \label{e1}
\end{align}

We also use Euler's identity
\[
(-q; q)_\infty = \frac{1}{(q; q^2)_\infty}=\frac{E_2}{E_1}.
\]

\section{Combinatorial Proofs Modulo $4$ and $8$}
In this section, we give a direct combinatorial proof of Theorems \ref{thm:q2} and \ref{thm:q3}. The key observation is that the contribution of a partition to the parity bias which depends only on its largest part and its number of distinct part sizes.
\begin{lemma} \label{lem:9}
Let $\lambda$ be a partition of $n$, and let $\ell$ denote the
number of distinct part sizes of $\lambda$. Let $L(\lambda)$
denote the largest part of $\lambda$. Then, for $n\geq 1$,
\[
\overline{\mathcal{M}}(n)
=
\sum_{\lambda\vdash n}
2^{\ell}
(-1)^{L(\lambda)-\ell}.
\]
\end{lemma}

\begin{proof}[Proof of Lemma \ref{lem:9}]
Let $\lambda$ be a partition of $n$ with $\ell$ distinct part sizes. Then the number of missing integers is $L(\lambda)-\ell$ and $\lambda$ lies under exactly $2^{\ell}$ overpartitions, because the first occurrence of each distinct part size may or may not be overlined. Again, since overlining does not change the numerical values of the parts, it does not affect the number of missing integers. Consequently, all $2^{\ell}$ overpartitions associated with $\lambda$ have the same sign; $(-1)^{L(\lambda)-\ell}.$ For example, the four overpartitions associated with the partition $(2,1,1)$ collectively contribute $+4$.

It follows that
\begin{align*}
    \overline{\mathcal{M}}(n) = \sum_{\lambda \vdash n}2^{\ell}(-1)^{L(\lambda)-\ell}.
\end{align*}
\end{proof}

\begin{proof}[Proof of Theorem \ref{thm:q2}]
 From Lemma \ref{lem:9} we get

\begin{align}
\overline{\mathcal{M}}(n) &\equiv \sum_{L(\lambda) \vert n}2(-1)^{L(\lambda)-1} \nonumber \\[1ex]
                          &\equiv 2\sum_{L(\lambda) \vert n} 1 \pmod{4}, \nonumber \\[1ex]
                          &\equiv 2d(n) \pmod{4}. \label{come2}
\end{align}
Where $d(n)$ denotes the number of positive divisors of $n$.

Recall that $d(n) \equiv 0 \pmod{2},$ if $n$ is not a perfect square and $d(n) \equiv 1 \pmod{2},$ if $n$ is a perfect square. So from \eqref{come2} we get, $\overline{\mathcal{M}}(n) \equiv 0 \pmod{4},$ if $n$ is not a perfect square and $\overline{\mathcal{M}}(n) \equiv 2 \pmod{4},$ if $n$ is a perfect square.

\end{proof}

\begin{proof}[Proof of Theorem \ref{thm:q3}]
Let $\mathcal{P}_{2}(n)=\{ \lambda \vdash n : \ell=2\}$. Then by Lemma \ref{lem:9}, we obtain
  \begin{align}
  \overline{\mathcal{M}}(n) &= 2\sum_{L(\lambda) \vert n}(-1)^{L(\lambda)-1}+4\sum_{\lambda \vert \mathcal{P}_{2}(n)}(-1)^{L(\lambda)-2} \pmod{8}, \nonumber \\[1ex]
                            &= 2\sum_{L(\lambda) \vert n}(-1)^{L(\lambda)-1}+4F_{2}(n) \pmod{8}. \label{e26}
  \end{align}
  Where $F_{2}(n)=\lvert \mathcal{P}_{2}(n) \rvert $.\\
  Moreover, $F_{2}(n) \equiv F'_{2}(n) \pmod{2},$ where $F'_{2}(n) : \#\{\text{self conjugate two size partitions of $n$}\}.$ Therefore from \eqref{e26},

  \begin{align}
  \overline{\mathcal{M}}(n) &= 2\sum_{L(\lambda) \vert n}(-1)^{L(\lambda)-1}+4F'_{2}(n) \pmod{8}. \label{ec4}
  \end{align}

  \textbf{Case 1: ($n$ is odd)} Since $n$ is odd so all divisors are odd too, so 
  \begin{align*}
\sum_{L(\lambda) \vert n}2(-1)^{L(\lambda)-1} &\equiv 2d(n) \pmod{8}.
\end{align*}
 On the other hand, if $\lambda =(a^{i},b^{j}) \in F'_{2}(n)$ then, $a=i+j,\ b=i$. Consequently $i(i+j)+ji=i(i+2j)=ik=n,$ where $k=i+2j > i$ and $i \equiv k \pmod{2}.$ Since every factor pair of an odd number consists of two odd factors. The number of unordered pairs $i<k$ is
 \[
 F'_{2}(n)=\frac{d(n)-\omega}{2},
 \]
 where 
 \[
 \omega =
 \begin{cases}
 1 \ &\text{If} \ n \ \text{is a square,} \\[1ex]
 0 \ &\text{otherwise.}
 \end{cases}
 \]
 So from \eqref{ec4} we have,
 \begin{align*}
  \overline{\mathcal{M}}(n) &= 2d(n)+4\frac{d(n)-\omega}{2} \pmod{8}, \\[1ex]
                            &= 4d(n)-2\omega \pmod{8}.
\end{align*}
That is,
\[
\overline{\mathcal{M}}(n) =
\begin{cases}
 2 \pmod{8} \ &\text{If} \ n \ \text{is a square and odd,} \\[1ex]
 0 \pmod{8} \ &\text{If} \ n \ \text{is not a square.}
\end{cases}
\]
\textbf{Case 2: ($n$ is even)} Suppose $n=2^{m}o,$ where $m \ge 1,\ o$ is an odd number. Then
\[
 \sum_{L(\lambda) \vert n}(-1)^{L(\lambda)-1} = \ d(o)-jd(o) \ = \ (1-j)d(n).
\]

when $j=1$, there are no factor pairs $i<k$ with $ik=n$ and $i \equiv k \pmod{2}$, so $F'_{2}(n)=0.$ If $j \ge 2$ then both $i$ and $k$ must be even. Suppose $i=2x$ and $k=2y$ where $y>x$. Therefore $xy=\frac{n}{4}$, thus 

\begin{align*}
F'_{2}(n) &= \frac{d(\frac{n}{4})-\omega}{2} \ = \frac{(j-1)d(o)-\omega}{2}.
\end{align*}
where 
 \[
 \omega =
 \begin{cases}
 1 \ &\text{If} \ n \ \text{is a square,} \\[1ex]
 0 \ &\text{otherwise.}
 \end{cases}
 \]
So we have,
 \begin{align*}
  \overline{\mathcal{M}}(n) &= 2d(o)(1-j)+4\frac{(j-1)d(o)-\omega}{2} \pmod{8}, \\[1ex]
                            &=-2\omega  \pmod{8}.
 \end{align*}
 That is,
\[
\overline{\mathcal{M}}(n) =
\begin{cases}
 6 \pmod{8} \ &\text{If} \ n \ \text{is a square and even,} \\[1ex]
 0 \pmod{8} \ &\text{If} \ n \ \text{is not a square.}
\end{cases}
\]
\end{proof}

Again, for $n=0$ the empty overpartition is the only even overpartition of zero. Since it  has no missing integers, its contribution to the parity bias is $+1$. Hence, $\overline{\mathcal{M}}(0)=1$.

\section{Generating Function Proof Modulo $8$}

\begin{proof}[Proof of Theorem \ref{lem:q3}]
Let,
\begin{align*}
    E(q) =& \prod_{k\ge 1} (\ 1+3q^k \ ), \\
         =& \prod_{k\ge 1} \left( \ (1-q^k)+4q^k \ \right), \\
         =& \prod_{k\ge 1}(1-q^k) \left( \ 1+4\frac{q^k}{1-q^k} \ \right).
\end{align*}
Since each term $\frac{4q^k}{1-q^k}$ is divisible by $4$, every product involving two or more distinct terms is divisible by $16$. Therefore, coefficientwise,
\begin{align}
    E(q)  =& (q;q)_{\infty} \left( \ 1+4 \sum_{k \ge 1}\frac{q^k}{1-q^k} \ \right) \pmod{8}. \label{e2}
\end{align}
Consequently, the congruence in \eqref{e2} also holds modulo $16$. Again expanding each geometric series, we obtain
\[
\begin{aligned}
\sum_{k\geq1}\frac{q^k}{1-q^k}
&=\sum_{k\geq1}\sum_{j \geq1}q^{kj},\\
&=\sum_{n\geq1}d(n)q^n.
\end{aligned}
\]

Since $d(n)$ counts the number of positive divisors
of $n$, we have
\begin{align}
    E(q)  =& (q;q)_{\infty} \left( \ 1+4 \sum_{n \ge 1} d(n)q^{n} \ \right) \pmod{8}. \label{e3}
\end{align}

Recall that $d(n)$ is odd if and only if $n$ is a perfect square, 
\begin{equation}\label{e4}
4d(n) \equiv 
\begin{cases}
\begin{aligned}
& 4 \ \pmod{8}
\end{aligned}
& \text{if } n=k^2,\\[1ex]
\begin{aligned}
& 0 \ \pmod{8}
\end{aligned}
& \text{otherwise }.
\end{cases}
\end{equation}

Now from \eqref{e3} and \eqref{e4} we get,
\begin{align*}
    E(q)  =& (q;q)_{\infty} \left( \ 1+4 \sum_{k \ge 1} q^{k^2} \ \right) \pmod{8}. \\
\end{align*}
Therefore,
\begin{align}
    \overline{\mathcal{M}}(q)  =& \frac{E(q)}{(-q;q)_{\infty}}, \nonumber\\
                               \equiv& \ \frac{E_{1}^{2}}{E_2}\left( \ 1+4 \sum_{k \ge 1} q^{k^2} \ \right) \pmod{8}, \nonumber\\
                               \equiv& \ \phi(-q) \left( \ 1+4 \sum_{k \ge 1} q^{k^2} \ \right) \pmod{8}. \label{e5} 
\end{align}
Finally, $\phi(-q) \equiv 1 \pmod{2},$ so
\begin{align*}
    4\phi(-q)\sum_{k \ge 1} q^{k^2} \equiv 4\sum_{k \ge 1} q^{k^2}  \pmod{8}, \\
\end{align*} 
and the theorem follows.
\end{proof}

\begin{proof}[Proof of Theorem \ref{thm:q3}]
    From \eqref{e1} and Theorem \ref{lem:q3}, we get
    \begin{equation}
        \phi(-q) +4 \sum_{k \ge 1} q^{k^2} \equiv 1+2 \sum_{j \ge 1}(-1)^jq^{j^2} +4 \sum_{k \ge 1} q^{k^2}  \pmod{8}. \label{e31}
    \end{equation}
    Comparing coefficients of $q^n$ in \eqref{e31}, for $n = 0$ the coefficient is $1$. For $n = j^2$ with $j \ge 1$ the coefficient is $2(-1)^j + 4 $, that is $6$ for even $j$ and $2$ for odd $j$. For nonsquare value of $n$, the coefficient is $0$. These are the four cases of Theorem~\ref{thm:q3}.
\end{proof}

\section{Generating Function Proof Modulo $16$}

\begin{proof}[Proof of Theorem \ref{lem:q4}]
The congruence for $E(q)$ in \eqref{e2} already holds modulo 16.
Therefore,
\begin{align*}
    \overline{\mathcal{M}}(q)  =& \frac{E(q)}{(-q;q)_{\infty}}, \\
                               \equiv& \phi(-q) \left( \ 1+4 \sum_{n \ge 1} d(m)q^{m} \ \right) \pmod{16}. 
\end{align*}
Since
\begin{align}
    4\phi(-q) \sum_{m \ge 1} d(m)q^{m} =4\sum_{m \ge 1} d(m)q^{m}+ 8\sum_{i \ge 1}\sum_{j \ge 1} (-1)^{j}d(i)q^{i+j^2}. \label{e7}
\end{align}
For modulo $16$, 
\[
8(-1)^{j}d(i) \equiv 8\cdot 1_{\{i \ \text{square}\}},
\]
so the coefficient of $q^{N}$ in the double sum is $\equiv 8t(N)$, where
\begin{align*}
    t(N):=& \# \{(i,j)\in \mathbb{Z}_{+}^{2} \ : \ i^2 + j^2 = N \ \}.
\end{align*}

Furthermore,
\begin{equation}\label{e8}
8d(m) \equiv 
\begin{cases}
\begin{aligned}
&  8 \hspace{4.8mm}  \pmod{16}
\end{aligned}
& \text{if } m=k^2,\\[1ex]
\begin{aligned}
& 0 \hspace{4.8mm} \pmod{16}
\end{aligned}
& \text{otherwise }.
\end{cases}
\end{equation}
Combining \eqref{e7} and \eqref{e8}, we obtain
\begin{align}
    \sum_{n\ge 0}\overline{\mathcal{M}}(N)q^N    \equiv& 1+2\sum_{m\ge 1}(-1)^{m}q^{m^2} + 4\sum_{m \ge 1} d(m)q^{m}+ 8\sum_{m \ge 1 }t(m)q^{m} \pmod{16}. \label{e91}
\end{align}
\end{proof}

\begin{proof}[Proof of Theorem \ref{thm:q4}]
Let $N=4n+2=2m$ with odd $m$. Since gcd$(2,m)=1$, $d(N)=d(2)d(m)=2d(m).$ Hence 
\begin{equation*}
4\sum_{n \ge 1} d(n)q^{n} \equiv 
\begin{cases}
\begin{aligned}
& 8 \ \pmod{16}
\end{aligned}
& \text{if } n=2k^2, \ k \ \text{is odd},\\[1ex]
\begin{aligned}
& 0 \ \pmod{16}
\end{aligned}
& \text{otherwise }.
\end{cases}
\end{equation*}

On the other hand, if $i^2+j^2 = N \equiv 2 \ \pmod{4}$ then $i,j$ are both odd. Solution with $i \ne j$ come in pairs $(i,j),(j,i),$ so $t(N)$ is odd if and only if $N=2j^{2}$ with $j$ odd. Thus
\begin{equation*}
8\sum_{n \ge 1} t(n)q^{n} \equiv 
\begin{cases}
\begin{aligned}
& 8 \ \pmod{16}
\end{aligned}
& \text{if } n=2{j}^2, \ j \ \text{is odd},\\[1ex]
\begin{aligned}
& 0 \ \pmod{16}
\end{aligned}
& \text{otherwise }. 
\end{cases}
\end{equation*}

Both contributions equal $8 \pmod{16}$ exactly when $N =2k^{2}$ with $k$ odd, and both vanish otherwise; the theta term is absent because $N \equiv 2 \pmod{4}$ is not a square. Adding we get,
\begin{align*}
    \overline{\mathcal{M}}(4n+2) \equiv \ 0 \pmod{16}.
\end{align*}
\end{proof}

\begin{proof}[Proof of Theorem \ref{thm:q5}]
We recall the equation \eqref{e91}
\begin{align*}
    \sum_{n\ge 0}\overline{\mathcal{M}}(N)q^{N}   \equiv 1+2\sum_{i\ge 1}(-1)^{i}q^{i^2} + 4\sum_{m \ge 1} d(m)q^{m}+ 8\sum_{j \ge 1 }t(j)q^{j} \pmod{16}.
\end{align*}
For $N=2^n$ we have $ d(N)=n+1$.\\
\medskip
\noindent\textbf{Case 1: ($n=0$)} Here $N=1$; by \eqref{e91}
\begin{align}
    \overline{\mathcal{M}}(1) \equiv& \ 2 \pmod{16}. \label{q50}
\end{align}
Since $d(1)=1$ and $t(1)=0.$

\medskip
\noindent\textbf{Case 2: ($n \ge 2$ is even)} Here $N=2^n=(2^{\frac{n}{2}})^{2}$ with $2^{\frac{n}{2}}$ even, so the theta term $\sum_{n\ge 1}J(n)q^n=2\sum_{j\ge 1}(-1)^{j}q^{j^2}$ in \eqref{e91} contributes $+2$ to the coefficient of $q^N$. Moreover $t(N) = 0:$ if $4\ \vert \ i^2 +j^2$ then $i, j$ are both even, and dividing by $2$ repeatedly leads to $i^2 + j^2 = 1$, which has no positive integers solution.

Therefore from \eqref{e91}
\begin{align}
    \sum_{n\ge 0}\overline{\mathcal{M}}(2^{2n})q^n   \equiv& \ 8n+6 \pmod{16}. \label{q51}
\end{align}
\medskip
\noindent\textbf{Case 2a: ($n\equiv 0 \pmod{4}$)} From \eqref{q51}
\begin{align}
    \sum_{n\ge 0}\overline{\mathcal{M}}(2^{4n})q^n   \equiv& \ 8(2n)+6 \pmod{16}, \nonumber\\
                                                \equiv& \ 6 \pmod{16}. \label{q52}
\end{align}

\medskip
\noindent\textbf{Case 2b: ($n\equiv 2 \pmod{4}$)} From \eqref{q51}
\begin{align}
    \sum_{n\ge 0}\overline{\mathcal{M}}(2^{4n+2})q^n   \equiv& \ 8(2n+1)+6 \pmod{16}, \nonumber \\
                                                \equiv& \ 14 \pmod{16}. \label{q53}
\end{align}

\noindent\textbf{Case 3: ($n$ is odd)} Here $N=2^n,\ n\equiv 1 \pmod{2}$. Comparing the coefficients of $\sum_{n\ge 1}J(n)q^n = 2\sum_{j\ge 1}(-1)^{j}q^{j^2}$ for odd $n$, no such integer $j$ exists. That is, the theta term is absent since $2^n$ is not a square. Solutions with $i \ne j$ occure in pairs. So $t(2^n)$ is odd iff $2i^{2} = 2^{n}$, i.e. $i = 2^{\frac{n-1}{2}}$, which exists for every odd $n$. Therefore from \eqref{e91}
\begin{align}
    \sum_{n\ge 0}\overline{\mathcal{M}}(2^{2n+1})q^n   \equiv& \ 8n \pmod{16}. \label{q54}
\end{align}
\medskip
\noindent\textbf{Case 3a: ($n\equiv 1 \pmod{4}$)} From \eqref{q54}
\begin{align}
    \sum_{n\ge 0}\overline{\mathcal{M}}(2^{4n+1})q^n   \equiv& \ 8(2n) \pmod{16}, \nonumber\\
                                                   \equiv& \ 0 \pmod{16}. \label{q55}
\end{align}

\medskip
\noindent\textbf{Case 3b: ($n\equiv 3 \pmod{4}$)} From \eqref{q54}
\begin{align}
    \sum_{n\ge 0}\overline{\mathcal{M}}(2^{4n+3})q^n   \equiv& \ 8(2n+1) \pmod{16}, \nonumber\\
                                                   \equiv& \ 8 \pmod{16}. \label{q56}
\end{align}

Combining the preceding cases \eqref{q50}, \eqref{q52}, \eqref{q53}, \eqref{q55}, \eqref{q56} establishes the asserted congruence.
\end{proof}

\begin{proof}[Proof of Theorem \ref{thm:q6}]
We recall the equation \eqref{e91}
\begin{align*}
    \sum_{n\ge 0}\overline{\mathcal{M}}(p^n)q^n   \equiv 1+2\sum_{i\ge 1}(-1)^{i}q^{i^2} + 4\sum_{m \ge 1} d(m)q^{m}+ 8\sum_{j \ge 1 }t(j)q^{j} \pmod{16}.
\end{align*}
Since $p^n$ is odd, it cannot be of the form $2i^{2}$, so $t(p^n)$ is even and $8t(p^n) \equiv 0 \pmod{16}$. Therefore
\begin{align}
    \sum_{n\ge 0}\overline{\mathcal{M}}(p^n)q^n   \equiv 1+2\sum_{i\ge 1}(-1)^{i}q^{i^2} + 4\sum_{m \ge 1} d(m)q^{m} \pmod{16}. \label{q61}
\end{align}
Moreover,
\[
d(p^n)=(n+1)
\]

\medskip
\noindent\textbf{Case 1: ($n$ is even)} If $n$ is even, $p^n = (p^{\frac{n}{2}})^{2}$ with $p^{\frac{n}{2}}$ odd, so the theta term $\sum_{n\ge 1}J(n)q^{n}$ contributes $-2$. Therefore from \eqref{q61}
\begin{align}
    \overline{\mathcal{M}}(p^{2n})\equiv& \ 8n+2 \pmod{16}. \label{q62}
\end{align}

\medskip
\noindent\textbf{Case 1a: ($n\equiv 0 \pmod{4}$)} From \eqref{q62}
\begin{align}
    \overline{\mathcal{M}}(p^{4n})\equiv&  \ 2 \pmod{16}. \label{q63}
\end{align}

\medskip
\noindent\textbf{Case 1b: ($n\equiv 2 \pmod{4}$)} From \eqref{q62}
\begin{align}
    \overline{\mathcal{M}}(p^{4n+2})\equiv& \ 10 \pmod{16}. \label{q64}
\end{align}
\medskip
\noindent\textbf{Case 2: ($n$ is odd)} Here $N=p^n,\ n\equiv 1 \pmod{2}$. Comparing the coefficients of $\sum_{n\ge 1}J(n)q^n = 2\sum_{j\ge 1}(-1)^{j}q^{j^2}$  for odd $n$, we don't get any such $j$. That is, $J(p^{2n+1})\equiv 0.$  Therefore from \eqref{q61}
\begin{align}
    \overline{\mathcal{M}}(p^{2n+1})\equiv& \ 8n+8. \pmod{16}. \label{q65}
\end{align}
\medskip
\noindent\textbf{Case 2a: ($n\equiv 1 \pmod{4}$)} From \eqref{q65}
\begin{align}
    \overline{\mathcal{M}}(p^{4n+1})\equiv& \ 8 \pmod{16}. \label{q66}
\end{align}
\medskip
\noindent\textbf{Case 2b: ($n\equiv 3 \pmod{4}$)} From \eqref{q65}
\begin{align}
    \overline{\mathcal{M}}(p^{4n+3})\equiv&  \ 0 \pmod{16}. \label{q67}
\end{align}

Combining the preceding cases \eqref{q63}, \eqref{q64}, \eqref{q66}, \eqref{q67} establishes the asserted congruence.

\end{proof}

\section{Concluding Remarks}
The congruence established in Theorem \ref{lem:q4} also yields several interesting congruences modulo $16$ for certain arithmetic sequences. In particular, we have the following results.
\begin{theorem} \label{thm:q7}
Let $p$ be an odd prime and $e \ge 2,\ e\equiv 0 \pmod{2},\ f\equiv 0 \pmod{2}$
    \begin{equation*}
\overline{\mathcal{M}}(2^ep^f) \equiv 
\begin{cases}
\begin{aligned}
& 6 \ \pmod{16}
\end{aligned}
& \text{if } e\equiv f \pmod{4}, \\[1ex]
\begin{aligned}
& 14 \ \pmod{16}
\end{aligned}
& \text{if } e\not\equiv f \pmod{4}.  \\[1ex]
\end{cases}
\end{equation*}
\end{theorem}

\begin{theorem} \label{thm:q8}
Let $p$ be an odd prime and $e\equiv 1 \pmod{2},\ f\equiv 0 \pmod{2}$
    \begin{equation*}
\overline{\mathcal{M}}(2^ep^f) \equiv 
\begin{cases}
\begin{aligned}
& 0 \ \pmod{16}
\end{aligned}
& \text{if } e\equiv 1 \pmod{4}, \\[1ex]
\begin{aligned}
& 8 \ \pmod{16}
\end{aligned}
& \text{if } e \equiv 3 \pmod{4}. \\[1ex]
\end{cases}
\end{equation*}
\end{theorem}

\begin{theorem} \label{thm:q9}
Let $p$ be an odd prime and $e\equiv 0 \pmod{2}, f\equiv 1 \pmod{2}$
    \begin{equation*}
\overline{\mathcal{M}}(2^ep^f) \equiv 
\begin{cases}
\begin{aligned}
& 8 \ \pmod{16}
\end{aligned}
& \text{if } f \equiv 1 \pmod{4}, \\[1ex]
\begin{aligned}
& 0 \ \pmod{16}
\end{aligned}
& \text{if } f \equiv 3 \pmod{4}.  \\[1ex]
\end{cases}
\end{equation*}
\end{theorem}

\begin{theorem} \label{thm:q11}
Let $p< q$ be two odd prime and $g\equiv 0 \pmod{2}, h\equiv 0 \pmod{2}$
    \begin{equation*}
\overline{\mathcal{M}}(p^gq^h) \equiv 
\begin{cases}
\begin{aligned}
& 2 \ \pmod{16}
\end{aligned}
& \text{if } g\equiv h \pmod{4}, \\[1ex]
\begin{aligned}
& 10 \ \pmod{16}
\end{aligned}
& \text{if } g\not\equiv h \pmod{4}.  \\[1ex]
\end{cases}
\end{equation*}
\end{theorem}

\begin{theorem} \label{thm:q12}
Let $p<q$ be two odd prime and $g \equiv 0 \pmod{2}, h \equiv 1 \pmod{2}$
    \begin{equation*}
\overline{\mathcal{M}}(p^gq^h) \equiv 
\begin{cases}
\begin{aligned}
& 8 \ \pmod{16}
\end{aligned}
& \text{if } h\equiv 1 \pmod{4}, \\[1ex]
\begin{aligned}
& 0 \ \pmod{16}
\end{aligned}
& \text{if } h\equiv 3 \pmod{4}.  \\[1ex]
\end{cases}
\end{equation*}
\end{theorem}

\begin{theorem} \label{thm:q13}
Let $2\le p<q$ be two prime and $g \equiv 1 \pmod{2}, h \equiv 1 \pmod{2}$
    \begin{equation*}
\overline{\mathcal{M}}(p^gq^h) \equiv 0 \pmod{16}. 
\end{equation*}
\end{theorem}

\begin{proof}[Proof of Theorem \ref{thm:q7}]
    Since both $e,f$ are even, we may write $n=(2^{\frac{e}{2}}p^{\frac{f}{2}})^2.$ Again $d(2^ep^f)=ef+e+f+1=4(\frac{e}{2}{\frac{f}{2}})+2(\frac{e}{2}+{\frac{f}{2}})+1.$ If $\frac{e}{2},{\frac{f}{2}}$ have the same parity, then their sum is even so $d(2^ep^f) \equiv 1 \pmod{4}$ if $e \equiv f \pmod{4}.$ On the other hand if $\frac{e}{2},{\frac{f}{2}}$ both are opposite parities, then their sum will be odd so $d(2^ep^f) \equiv 3 \pmod{4}$ if $e \not\equiv f \pmod{4}.$ Now for the $t(n)$ if $i=j$ then $2i^2=2^ep^f$, that is $i^2=2^{e-1}p^f$, no such integer $i$ exists. So $i\ne j$, that is each solution come with a pair, so $t(2^ep^f) \equiv 0 \pmod{2}.$ Applying  Theorem \ref{lem:q4}, we obtain

    \[
    \begin{aligned}
          \overline{\mathcal{M}}(2^ep^f)  &\equiv 6 \ \pmod{16} &\text{if } e\equiv f \pmod{4}.
      \end{aligned}
    \]
    Moreover,
    \[
    \begin{aligned}
          \overline{\mathcal{M}}(2^ep^f) &\equiv 14 \ \pmod{16} &\text{if } e\not\equiv f \pmod{4}.
      \end{aligned}
    \]
\end{proof}

\vspace{5mm}
\begin{table}[htbp]
\centering
\renewcommand{\arraystretch}{1.3}
\setlength{\tabcolsep}{7pt}
\begin{tabular}{|c|c|c|c|}
\hline
\textbf{N}
& \textbf{Square contribution}
& \(\boldsymbol{d(N)\pmod 4}\)
& \(\boldsymbol{t(N)\pmod 2}\) \\
\hline
$2^{e}p^{f}$; $e,f$ even &  2 & 1 or 3 & 0 \\
$2^{e}p^{f}$; $e$ odd, $f$ even &  0  & 2 or 0 & 1 \\
$2^{e}p^{f}$; $e$ even, $f$ odd & 0  & 2 or 0 & 0 \\
$p^{g}q^{h}$; $g,h$ even & -2 & 1 or 3 & 0 \\
$p^{g}q^{h}$; $g$ even, $h$ odd & 0  & 2 or 0 & 0 \\
$p^{g}q^{h}$; $g,h$ odd & 0  & 0 & 0 \\
\hline
\end{tabular}
\vspace{2mm}
\caption{Contributions of $d(N),\ t(N)$ in the modulo 16 formula of Theorem \ref{lem:q4}}
\label{tab}
\end{table}

The proofs of theorems \ref{thm:q8}-\ref{thm:q13} follow from the same general approach. In each case, we evaluate the divisor function modulo $4$ and the representation function $t(N)$ modulo $2$, and then apply the congruence established in Theorem \ref{lem:q4}.

\begin{remark}
Aniceto and Ballantine \cite{AnicetoBallantine} recently gave combinatorial proofs of several
results of \cite{BhoriaEyyunniSantra}. We provide combinatorial proofs of Theorem \ref{thm:q2} and \ref{thm:q3}. Finding purely combinatorial proofs of the remaining congruences modulo $16$ remains an interesting problem for future investigation.
\end{remark}

\begin{theorem} \label{thm:q14}
For every $n \ge 0,$
    \begin{align*}
    \sum_{n\ge 0}\overline{\mathcal{M}}(n)q^n    \equiv& 1+2\sum_{n\ge 1}(-1)^{n}q^{n^2} + 4\sum_{n \ge 1} d(n)q^{n}+ 8\sum_{m \ge 1}\sum_{k \ge 1}(-1)^{k} d(m)q^{m+k^2} \\
    &+ 16\sum_{0<i< j }\sum_{a,b \ge 1 }q^{ai+bj} \pmod{32}.
    \end{align*}
\end{theorem}

\begin{proof}[Proof of Theorem \ref{thm:q14}]
Since each term $\frac{4q^k}{1-q^k}$ is divisible by $4$, every product involving
three or more distinct terms is
divisible by $4^3=64$, and hence vanishes
modulo $32$. Therefore, truncating the product after its quadratic terms gives

\begin{align*}
    \overline{\mathcal{M}}(q) &\equiv  \phi(-q)\left( 1+4\sum_{k\ge 1}\frac{q^k}{1-q^k} +16\sum_{1 \le i <                                            j}\frac{q^{i+j}}{(1-q^i)(1-q^j)} \right) \pmod{32},\\
                              &\equiv \left(1+2\sum_{i\ge 1}(-1)^{i}q^{i^2} \right)\left( 1+4\sum_{m\ge 1}d(m)q^m +16\sum_{0<i< j }\sum_{a,b \ge 1 }q^{ai+bj} \right) \pmod{32}.
\end{align*}
Expanding the product and discarding the term $32\sum_{0<i< j }\sum_{a,b \ge 1 }q^{ai+bj},$ whose coefficient is a multiple of 32, gives
\begin{align*}
    \overline{\mathcal{M}}(q) &\equiv 1+2\sum_{n\ge 1}(-1)^{n}q^{n^2} +4\sum_{n\ge 1}d(n)q^n + 8\sum_{m \ge 1}\sum_{k \ge 1}(-1)^{k} d(m)q^{m+k^2} \\
    &+16\sum_{0<i< j }\sum_{a,b \ge 1 }q^{ai+bj} \pmod{32}.
\end{align*}
\end{proof}

We introduce the following generating functions:
\begin{align*}
A(q)&:=\sum_{j\geq 1}(-1)^j q^{j^2}, \\
B(q)&:=\sum_{m\geq 1}d(m)q^m, \\
C(q)&:=\sum_{m,k\geq 1}(-1)^k d(m)q^{m+k^2}, \\
D(q)&:=\sum_{0<i<j}\sum_{a,b\geq 1}q^{ai+bj},
\end{align*}
where $d(m)$ denotes the number of positive divisors of $m$.

By Theorem \ref{thm:q14}, we have
\begin{equation}
\sum_{n\geq 0}\overline{\mathcal{M}}(n)q^n
\equiv
1+2A(q)+4B(q)+8C(q)+16D(q)
\pmod{32}.
\label{eq:5.9}
\end{equation}

For convenience, let $a(n)$, $b(n)$, $c(n)$, and
$\delta(n)$ denote the coefficients of $q^n$ in
$A(q)$, $B(q)$, $C(q)$, and $D(q)$, respectively.
Thus, for $n\geq 1$,
\begin{align*}
a(n)
&=
\begin{cases}
(-1)^j,& n=j^2\text{ for some }j\geq 1,\\
0,& \text{otherwise},
\end{cases}
\\
b(n)&=d(n),\\
c(n)&=
\sum_{k=1}^{\lfloor\sqrt{n-1}\rfloor}
(-1)^k d(n-k^2),\\
\delta(n)&=
\#\left\{
(i,j,a,b)\in\mathbb Z_{>0}^4:
i<j,\ ai+bj=n
\right\}.
\end{align*}

Consequently, the coefficient form of \eqref{eq:5.9} is
\begin{equation}
\overline{\mathcal{M}}(n)\equiv
2a(n)+4b(n)+8c(n)+16\delta(n)
\pmod{32},
\qquad n\geq 1.
\label{eq:5.14}
\end{equation}
Also, $\overline{\mathcal{M}}(0)=1$.

\begin{theorem} \label{con:q2}
For every integer \(n\geq 1\),
\[
\delta(2^n)\equiv
\begin{cases}
0\pmod 2 &\text{if} \ n\equiv 2\pmod 4,\\
1\pmod 2 &\text{if} \ n\equiv 3\pmod 4,\\
1\pmod 2 &\text{if} \ n\equiv 0\pmod 4,\\
0\pmod 2 &\text{if} \ n\equiv 1\pmod 4.
\end{cases}
\]
Equivalently,
\[
\delta(2^{n+4})\equiv\delta(2^n)\pmod 2.
\]    
\end{theorem}

To prove Theorem \ref{con:q2}, we first establish the following two propositions.

\begin{proposition}\label{pro:q1}
    Let  $T(N)=\sum\limits_{m=1}^{N-1}d(m)d(N-m).$ and $\sigma(N)$ denotes the sum of positive divisors of $N$. Then for $N \ge 1$,
    \[
    \delta(N)=\frac{1}{2}(T(N)-\sigma(N)+d(N)),
    \]
    
\end{proposition}

\begin{proposition}\label{pro:q2}
    For $n\ge 1$,
    \[
    T(2^n)\equiv n^2 \pmod{4}.
    \]
\end{proposition}

\begin{proof}[Proof of Proposition \ref{pro:q1}]
    By definition, $T(N)=\# \{(a,i,b,j)\in \mathbb{Z}_{>0}^{4} : ai+bj=N \}.$ For every pair of positive integer $i$ and $j$, exactly one of the three possibilities holds: $i<j,\ i>j$ or $\ i=j.$ If we interchange the two pairs, $(a,i)\leftrightarrow (b,j)$ nothing will changed in the original equation $ai+bj=N .$  That is each cases $i<j$ and $i>j$ contributes $\delta(N).$ 

    If $i=j,$ then $ai+bi=(a+b)i=N.$ Thus $i \vert N$ and $a+b=\frac{N}{i}.$ So for each divisor $i\vert N$ there are exactly $\frac{N}{i}-1$ ordered positive integer pairs $(a,b).$ Thus,
    \[
    \sum\limits_{i\vert N}(\frac{N}{i}-1) = \sum\limits_{i\vert N}\frac{N}{i}-\sum\limits_{i\vert N}1 =\sigma(N)-d(N).
    \]
    By combining the all three cases, we get;
    \[
    T(N) = 2\delta(N)+ \sigma(N)-d(N).
    \]
    Therefore,
    \[
    \delta(N) = \frac{1}{2}(T(N)- \sigma(N)+d(N)).
    \]
\end{proof}

\begin{proof}[Proof of Proposition \ref{pro:q2}]
 By definition,
 \begin{align}
 T(2^n) &=\sum\limits_{m=1}^{2^{n}-1}d(m)d(2^{n}-m), \nonumber\\[1ex]
        &= d(2^{n-1})^2 + \sum\limits_{1\le m < 2^{n-1}}2d(m)d(2^{n}-m).\label{eq1}
 \end{align}
 
Again,
\[
2d(m)d(2^{n}-m) \equiv
\begin{cases}
 0 \pmod{4},  \hspace{1cm} d(m)d(2^{n}-m) \ \text{even,}\\
 2 \pmod{4},  \hspace{1cm} d(m)d(2^{n}-m) \ \text{odd.}\\
\end{cases}
\]
Since $d(m)d(2^{n}-m)$ is odd only when both divisor counts are odd. That is $d(m)d(2^{n}-m)$ is odd if and only if both $m$ and $2^{n}-m$ are squares.

Let, $m=u^2$ and $2^{n}-m=v^2.$ We obtain
\[
u^{2}+v^{2}=2^{n}, \ u,v \ge 1.
\]
If $n\ge 2,$ then 
\[
2^{n} \equiv 0 \pmod{4}.
\]
Therefore,
\begin{align}
u^{2}+v^2 \equiv 0 \pmod{4}. \label{eq2}
\end{align}
The only possibility is $u^{2}\equiv v^{2} \equiv o \pmod{4}$. Thus both $u$ and $v$ must be even. Therefore,
\[
u^{2}+v^{2} = 4u_{1}^{2}+4v_{1}^{2}=2^{n}.
\]
That is, $u_{1}^{2}+v_{1}^{2}=2^{n-2}.$ Repeating this argument finitely many times, we arrive at the following two possibilities.

\textbf{Case 1:} If $n$ is even, we obtain
\[
u_{r}^{2}+v_{r}^{2} =1.
\]
This is impossible since $u_{r},v_{r}$ are positive integers.

\textbf{Case 2:} If $n$ is odd, we obtain
\[
u_{r}^{2}+v_{r}^{2} =2.
\]
Since $u_{r},v_{r}$ are positive integers, necessarily  $u_{r}= v_{r}= 1.$ So the unique solution of the equation \eqref{eq2} is $u=v=2^{\frac{(n-1)}{2}}.$ So from \eqref{eq1} we get,
\begin{align*}
    T(2^{n}) &\equiv d(2^{n-1})^{2} \pmod{4},\\[1ex]
             &\equiv n^{2} \pmod{4}.
\end{align*}
\end{proof}

\begin{proof}[Proof of Theorem \ref{con:q2}]
From Proposition \ref{pro:q1} and \ref{pro:q2} for $n \ge 1 $ we get,
\begin{align*}
    \delta(2^{n}) &\equiv \frac{1}{2}(n^2- 2^{n-1}+1+n+1) \pmod{2},\\[1ex]
                  &\equiv \frac{n(n+1)}{2}+1 \pmod{2}.
\end{align*}
Now,
\begin{align*}
    \delta(2^{n+4}) &\equiv \frac{(n+4)(n+4+1)}{2}+1 \pmod{2},\\[1ex]
                    &\equiv \frac{n(n+1)}{2}+4n+11 \pmod{2}, \\[1ex]
                    &\equiv \delta(2^{n}) \pmod{2}.
\end{align*}
\end{proof}

Numerical\footnote{We have verified Conjecture \ref{con:q1} computationally for all integers $n$ with $n \le 30$.} data suggest the following conjecture.

\medskip
\noindent
\begin{conjecture} \label{con:q1}
    For every integer \(n\geq 2\),
\[
c(2^n)\equiv
\begin{cases}
2\pmod 4 &\text{if} \ n\equiv 2\pmod 4,\\
1\pmod 4 &\text{if} \ n\equiv 3\pmod 4,\\
0\pmod 4 &\text{if} \ n\equiv 0\pmod 4,\\
1\pmod 4 &\text{if} \ n\equiv 1\pmod 4.
\end{cases}
\]
Equivalently,
\[
c(2^{n+4})\equiv c(2^n)\pmod 4.
\]
\end{conjecture}

\medskip
\noindent

Now suppose that Conjecture \ref{con:q1} is true.
For every \(n>1\), we have
\[
a(2^{n+2\ell})=a(2^n)\ \ell \in \mathbb{N},
\]
\[
b(2^{n+8})\equiv b(2^n)\pmod 8,
\]
and
\[
\delta(2^{n+4})\equiv\delta(2^n)\pmod 2.
\]
Furthermore, Conjecture \ref{con:q1} implies that
\[
c(2^{n+4})\equiv c(2^n)\pmod 4.
\]

Therefore, by \eqref{eq:5.14}, we obtain
\begin{align*}
\overline{\mathcal{M}}(2^{n+8})
&\equiv
2a(2^{n+8})+4b(2^{n+8})+8c(2^{n+8})+16\delta(2^{n+8})
\pmod{32},\\
&\equiv
2a(2^n)+4b(2^n) +8c(2^n)+16\delta(2^n)
\pmod{32},\\
&\equiv \overline{\mathcal{M}}(2^n)\pmod{32}.
\end{align*}
Hence, under Conjecture \ref{con:q1} ,
\[
\overline{\mathcal{M}}(2^{n+8})\equiv \overline{\mathcal{M}}(2^n)\pmod{32}. \qquad(n>1).
\]

\medskip
\noindent
\begin{remark}
It would be interesting to extend these congruences to
moduli $2^n$, where $n\geq 5$.    
\end{remark}

For $k=1,2$ and $n>0$, the following
congruence holds:
\[
\overline{\mathcal{M}}(2^{n+2^k})\equiv \overline{\mathcal{M}}(2^n)\pmod{2^{2+k}}.
\]
This leads to the following question.

\medskip
\noindent
\textbf{Question 1:}
Does the following pattern
\[
\overline{\mathcal{M}}(2^{n+2^k})\equiv \overline{\mathcal{M}}(2^n)\pmod{2^{2+k}}.
\]
remain valid for $k\geq 3$ and sufficiently large $n$ ?

\subsection*{Acknowledgements}
The second author was partially supported by an institutional fellowship for doctoral research from Tezpur University, Assam, India.

\subsection*{Conflicts interests.} The authors declare that they have no Conflicts of interest.

\subsection*{Data availabilty.} No datasets were generated or analyzed during the current study.

\subsection*{AI disclosure. } The authors declare that the ideas, mathematical results and scientific content presented in this paper are their own work. During the preparation of this manuscript, ChatGPT (GPT-6, developed by OpenAI) was used solely as an auxiliary tool for language editing, proofreading and improving the presentation of the manuscript. The authors carefully reviewed and revised the suggested changes as appropriate and take full responsibility for the accuracy, originality, and integrity of the contents of this paper.


\begin{thebibliography}{99}

\bibitem{Andrews1984}
G.~E. Andrews,
\newblock \emph{The Theory of Partitions},
\newblock Cambridge University Press, Cambridge, 1984.

\bibitem{CorteelLovejoy2004}
S.~Corteel and J.~Lovejoy,
\newblock Overpartitions,
\newblock \emph{Transactions of the American Mathematical Society} \textbf{356} (2004), no.~4, 1623--1635.

\bibitem{GrabnerKnopfmacher}
P.~J. Grabner and A.~Knopfmacher,
\newblock Analysis of some partition statistics,
\newblock \emph{Ramanujan Journal} \textbf{12} (2006), 439--454.

\bibitem{AndrewsNewman2019}
G.~E. Andrews and D.~Newman,
\newblock Partitions and the minimal excludant,
\newblock \emph{Annals of Combinatorics} \textbf{23} (2019), no.~2, 249--254.

\bibitem{AndrewsNewman2020}
G.~E. Andrews and D.~Newman,
\newblock The minimal excludant in integer partitions,
\newblock \emph{Journal of Integer Sequences} \textbf{23} (2020), Article 20.2.3.

\bibitem{Chern2021}
S.~Chern,
\newblock Partitions and the maximal excludant,
\newblock \emph{Electronic Journal of Combinatorics} \textbf{28} (2021), no.~3, P3.13.

\bibitem{BhoriaEyyunniSantra}
S.~C. Bhoria, P.~Eyyunni, and S.~Santra,
\newblock On the number of missing integers in partitions,
\newblock \emph{International Journal of Number Theory} (2026).

\bibitem{AnicetoBallantine}
J.~Aniceto and C.~Ballantine,
\newblock Identities involving the number of missing integers in partitions--combinatorial proofs,
\newblock \emph{arXiv preprint arXiv:2608.00278}, 2026.

\bibitem{DuSingh}
J.~Q.~D. Du and G.~Singh,
\newblock The parity of the number of missing integers in partitions,
\newblock \emph{arXiv preprint arXiv:2611.07908}, 2026.

\end{thebibliography}
\end{document}